\documentclass[12pt,oneside,reqno]{amsart}

\usepackage{enumerate}
\numberwithin{equation}{section}
\newtheorem{Theorem}[subsection]{Theorem}

\newtheorem{Lemma}[subsection]{Lemma}
\newtheorem{Proposition}[subsection]{Proposition}

\theoremstyle{definition}
\newtheorem{Definition}[subsection]{Definition}
\newtheorem{Example}[subsection]{Example}

\theoremstyle{remark}
\newtheorem{Remark}[subsection]{Remark}

\usepackage{amssymb}        
\usepackage{mathrsfs}       
\usepackage{eucal}          
\usepackage{slashed}        
\usepackage{upgreek}		

\usepackage{geometry}
\usepackage[colorlinks=true,allcolors=blue]{hyperref} 

\usepackage[dvipsnames]{xcolor}
\usepackage{tikz-cd}
\usepackage{cancel}

\newcommand{\si}{\sigma}

\newcommand{\Z}{\mathbb{Z}}

\newcommand{\C}{\mathbb{C}}

\newcommand{\Fsl}{\mathfrak{sl}}

\newcommand{\Fosp}{\mathfrak{osp}}

\newcommand{\Fg}{\mathfrak{g}}

\newcommand{\Fh}{\mathfrak{h}}

\newcommand{\Fn}{\mathfrak{n}}

\DeclareMathAlphabet{\mathbbmsl}{U}{bbm}{m}{sl}
\newcommand{\II}{\mathbbmsl{I}} 

\newcommand{\DR}{\mathrm{DR}}
\newcommand{\op}{\operatorname}

\DeclareMathOperator{\Frac}{Frac}

\renewcommand{\tilde}{\widetilde}

\title[Extremal Projectors and Reduction Algebras for GWAs]{Extremal Projectors and Reduction Algebras for Generalized Weyl Algebras}
\author{Dustin Baker \and Jonas T. Hartwig}
\date{}

\address{Department of Mathematics, Iowa State University, Ames, IA-50011, USA}
\email{bakerd@iastate.edu}
\address{Department of Mathematics, Iowa State University, Ames, IA-50011, USA}
\email{jth@iastate.edu}
\urladdr{https://jthartwig.net}
\thanks{The authors were supported in part by the Army Research Office grant W911NF-24-1-0058.}

\begin{document}
\begin{abstract}
In this paper we prove that any affine generalized Weyl algebra (also known as a triangular GWA) of rank one, under mild conditions, has an extremal projector. Special cases include the known projectors for $\mathfrak{sl}_2$, $\mathfrak{osp}(1|2)$, and $\mathfrak{sl}(1|1)$, as well as for the quantum groups $U_q(\mathfrak{sl}_2)$ and $U_q(\mathfrak{sl}(1|1))$. New examples include Smith's and Rueda's algebras similar to $U(\mathfrak{sl}_2)$, 
as well as dynamical quantum algebras including the dynamical Weyl algebra and the diagonal reduction algebra of $\mathfrak{sl}_2$. In each case we compute the extremal projector explicitly. 
We also define and compute reduction algebra relations in some examples.
\end{abstract}
\maketitle
\tableofcontents

\section{Introduction}
The purpose of this paper is to bring two areas traditionally regarded as part of Lie theory into the realm of noncommutative ring theory: extremal projectors and reduction algebras.

Extremal projectors go back to Clebsch \cite{clebsch} but have been systematically studied since the 1970s \cite{AST}. They have many applications in representation theory and mathematical physics, see \cite{Tolstoy2005,Tolstoy2011} and references therein.

Reduction algebras form a family of closely related algebras also known as Mickelsson step algebras \cite{Mickelsson}, Zhelobenko algebras \cite{Zhelobenko1989,Zhelobenko1997}, transvector algebras.
Given a semisimple Lie algebra $\Fg$ with triangular decomposition $\Fg=\Fn_-\oplus\Fh\oplus\Fn_+$ and an algebra map $j:U(\Fg)\to B$ to some associative algebra $B$, the associated reduction algebra is $N/I$ where $I$ is the left ideal $B\cdot j(\Fn_+)$ in $B$, and $N$ is the normalizer of $I$ in $B$. Zhelobenko proved such algebras can be described using extremal projectors, and they have been further studied for example in \cite{KhoroshkinOgievetsky2008,HarWil2022}.

When reading the literature on these topics it is easy to mistakenly conclude that they are intrinsically part of the theory of semisimple Lie algebras and related structures, when in fact, as we show in this article, this is not the case.

In this paper we consider a class of algebras known in some places \cite{Khare} as triangular Generalized Weyl Algebras, which we will call affine Generalized Weyl Algebras. Affine here means we put some extra restrictions on the base ring $D$ to be a polynomial ring $D=R[t]$ over some subring $R$ with $\si(R)=R$, and $\si(t)=\xi t+ \eta$ where $\xi\in R^\times, \eta\in R$  (an affine transformation when $R$ is a field).

In Section \ref{sec:GWAs} we recall the definition of (rank one) generalized Weyl algebras, define the subclass of affine GWAs (AGWAs), and prove some preliminary lemmas.
In Section \ref{sec:P}, we define the Taylor extension and prove an existence and uniqueness theorem for extremal projectors for AGWAs.
We give a wide range of examples in Section \ref{sec:examples}.
In Section \ref{sec:truncated} we also consider the torsion case, in which the automorphism $\sigma$ has finite order. Modding out by $X^p$ and $Y^p$ leads to the notion of \emph{truncated} AGWAs. They also have extremal projectors, which now are finite sums. 
Lastly, we define reduction algebras associated to algebra maps out of an AGWA, and we give an example which displays some new features not present in the semisimple Lie algebra case.

\section{Affine Generalized Weyl Algebras}
\label{sec:GWAs}

Generalized Weyl algebras were introduced by Bavula \cite{Bavula1991}. Many examples have a form where $\si(t)=\xi t+\eta$ -- an affine expression, which enables a triangular decomposition. In \cite{Khare}, these were termed \emph{triangular GWAs}. Because the corresponding abbreviation TGWA conflicts with twisted generalized Weyl algebras \cite{MT1999}, and furthermore is unpronounceable, in this paper we use the terminology \emph{affine GWA}, abbreviated AGWA (pronounced ``agua'').

\begin{Definition}[Bavula \cite{Bavula1991}]
Let $D$ be a ring, $t\in D$ be central, and $\si$ be a ring automorphism of $D$. The \emph{generalized Weyl algebra} $D(\si,t)$ is the ring extension of $D$ by two (noncommuting) indeterminates $X$ and $Y$, subject to the following relations:
\begin{equation}\label{eq:GWArels}
YX=t,\quad XY=\si(t),\quad Xd=\si(d)X,\quad Yd=\si^{-1}(d)Y,\;\;\forall d\in D.
\end{equation}
If furthermore $D=R[t]$ (polynomial ring) for some subring $R$ such that $\si(R)= R$, then we say $D(\si,t)$ is an \emph{affine GWA}.
\end{Definition}

In any affine GWA, 
\begin{equation} \label{eq:sigma-on-t}
\sigma(t)=\xi t+\eta
\end{equation}
for some $\eta\in R$ and invertible $\xi\in R$.
In this paper, we will only work with affine GWAs in which $R$ is an integral domain.

\begin{Lemma} Let $A=D(\si,t)$ be any generalized Weyl algebra with commutative $D$. There is a unique anti-automorphism $\ast:A\to A$, $a\mapsto a^\ast$ determined by the conditions
\begin{equation}
    X^\ast = Y,\quad Y^\ast=X,\quad d^\ast = d,\;\;\forall d\in D.
\end{equation}
\end{Lemma}

\begin{proof}
    The relations are preserved. For example, formally applying $\ast$ to $YX=t$ we get $X^\ast Y^\ast = t^\ast \Leftrightarrow YX=t$.
\end{proof}

\begin{Lemma}
The following PBW property holds for an affine GWA $A=D(\si,t)$:
\begin{equation}
    A=\bigoplus_{m,n=0}^\infty R Y^m X^n
\end{equation}
and $R Y^m X^n=Y^m R X^n = Y^m X^n R$.
\end{Lemma} 

\begin{proof}
    This is well-known but we mention that the key point is that $Y^nX^n \in R+Rt+\cdots+R t^n$ and $t^n\in R+RYX+\cdots+RY^nX^n$. Now use the fact that any GWA has the decomposition $A=D\oplus (YD\oplus Y^2D\oplus\cdots)\oplus(DX\oplus DX^2\oplus\cdots)$ and that $D=R[t]$.
\end{proof}

\begin{Lemma} \label{lem:useful-lemma}
Let $A=R[t](\si,t)$ be an affine GWA.
\begin{enumerate}[{\rm (i)}]
\item For all $n\in\mathbb{Z}$,
\begin{equation} \label{eq:XYn}
\si^n(t) = \xi_n t + \eta_n
\end{equation} 
where $\xi_n$ and $\eta_n$ are determined recursively for $n\in \mathbb{Z}$ by
\begin{equation}\label{eq:xin-and-hn-rec}
\xi_n =\si(\xi_{n-1})\xi,\qquad \eta_n= \sigma(\xi_{n-1})\eta+\si(\eta_{n-1}), \qquad \xi_1 = \xi, \qquad \eta_1=\eta.
\end{equation}
\item For any nonnegative integer $n$, 
\begin{equation}\label{eq:xin-and-hn}
\begin{gathered}
\xi_n =  \si^{n-1}(\xi)\cdots\si(\xi)\xi ,\qquad \eta_n=\sum_{i=1}^n \si^i(\xi_{n-i})\si^{i-1}(\eta),\\
\xi_{-n}=\frac{1}{\si^{-1}(\xi)\si^{-2}(\xi)\cdots\si^{-n}(\xi)},\qquad \eta_{-n}= -\sum_{i=0}^{n-1}\si^{-i}(\xi_{-(n-i)})\si^{-(i+1)}(\eta).
\end{gathered}
\end{equation}
(Here $\xi_0=1$, $\eta_0=0$ by convention of empty products/sums).
\item For all $n\in \mathbb{Z}$, 
\begin{equation} \label{eq:sigma-minus-n-on-xin-and-etan}
\si^{-n}(\xi_n) = \frac{1}{\xi_{-n}}, \qquad \si^{-n}(\eta_n) = -\si^{-n}(\xi_n)\eta_{-n}. 
\end{equation}
\end{enumerate}
\end{Lemma} 

\begin{proof} 
(i) For $n\in \mathbb{Z}$,
\begin{align*}
    \si^n(t)&=\si(\si^{n-1}(t))=\si(\xi_{n-1}t+\eta_{n-1}) = \si(\xi_{n-1})\si(t)+\si(\eta_{n-1}) \\
    &\overset{\eqref{eq:sigma-on-t}}{=}\si(\xi_{n-1})(\xi t+\eta)+\si(\eta_{n-1}) = \si(\xi_{n-1})\xi t + \si(\xi_{n-1})\eta+\si(\eta_{n-1}).
\end{align*}

(ii) The proposed explicit formulas satisfy the recurrence relations for positive $n$:
\begin{align*}
\si^{n-1}(\xi)\cdots \si(\xi)\xi&=\sigma[\si^{n-2}(\xi)\cdots \si(\xi)\xi]\xi, \\
\sum_{i=1}^n\si^i(\xi_{n-i})\si^{i-1}(\eta) &= \si(\xi_{n-1})\eta + \si\left(\sum_{i=1}^{n-1} \si^i(\xi_{n-i})\si^{i-1}(\eta)\right).
\end{align*}
The proof of the negative case is similar.

(iii) Apply \eqref{eq:XYn} to $\si^{-n}(\si^n(t))=t$.
\end{proof}

\section{Extremal Projectors for AGWAs}
\label{sec:P}

\subsection{Taylor Extension of Affine GWAs}

Let $A=D(\si,t)$ be an affine GWA.
Let $A'=(R\setminus\{0\})^{-1}A$ be the Ore localization of $A$ at the denominator set $R\setminus\{0\}$. $A'$ is also an affine GWA. We will define a completion of $A'$ denoted $\bar A$. As a set, $\bar A$ is the set of expressions
\begin{equation}\label{eq:Taylor-sums}
    a=\sum_{m,n=0}^\infty a_{mn}Y^mX^n
\end{equation}
where $a_{mn}\in \Frac R$ satisfy the following property: There exists a positive integer $N=N(a)$ such that $a_{mn}=0$ whenever $|m-n|>N$. Thinking of $(a_{mn})$ as an infinite matrix, it means nonzero elements occur only along some wide enough diagonal band.

That $\bar A$ is closed under (finite) sums and contains $A'$ is obvious. Furthermore, $\bar A$ is closed under multiplication.

\begin{Definition}
We call the completion $\bar A$ the \emph{Taylor extension} of the affine generalized Weyl algebra $A=D(\si,t)$. 
\end{Definition}

The reason for this terminology is that when $A=U(\mathfrak{sl}_2)$, it coincides with the completion used for extremal projectors for Lie algebras, see e.g. \cite{Tolstoy2011} and references therein.

The algebra $\bar A$ is $\Z$-graded with respect to $\deg X=1, \deg Y=-1, \deg d=0\,\forall d\in D$.
We also need that the anti-automorphism $\ast$ extends to $\bar A$.

\subsection{The Extremal Projector}

\begin{Theorem}\label{thm:extremal-projector}
Suppose that $\eta_n\neq 0$ for all integers $n\ge 1$.
The Taylor extension  $\bar A$ of an affine GWA contains a unique element $P$ with the following properties:
\begin{enumerate}[{\rm (i)}]
\item $P$ is homogeneous of degree zero with respect to the $\Z$-gradation on $\bar A$,
\item $P\equiv 1 \;(\mathrm{mod}\; Y\bar A\cap \bar A X)$,
\item $XP=0$.
\end{enumerate}
Explicitly, $P$ is given by
\begin{equation}
    P = \sum_{n=0}^\infty \varphi_n Y^n X^n,
\end{equation}
where 
\begin{equation}\label{eq:phi_n}
\varphi_0=1,\qquad \varphi_n = \frac{\xi_{-n}}{\eta_{-n}\cdots \eta_{-2}\eta_{-1}},\;\forall n>0,
\end{equation}
and $\xi_n\in R^\times, \eta_n\in R$ were given in \eqref{eq:xin-and-hn}.
Furthermore, the following identities automatically hold:
\begin{equation}
 P^2=P,\quad P^\ast=P,\quad PY=0.
\end{equation}
\end{Theorem} 

\begin{proof} 
When $n$ is a positive integer, using \eqref{eq:GWArels} and \eqref{eq:XYn} we have
\begin{align*}
XY^nX^n &= \si(t)Y^{n-1}X^n=Y^{n-1}\si^n(t)X^n = Y^{n-1}(\xi_n t+\eta_n)X^n \\ 
&= \si^{-(n-1)}(\xi_n) Y^n X^{n+1} + \si^{-(n-1)}(\eta_n) Y^{n-1}X^n.
\end{align*}
Therefore,
\begin{align*} 
XP &= X+\sum_{n=1}^\infty \sigma(\varphi_n) XY^n X^n  \\ 
&= X+\sum_{n=1}^\infty \si(\varphi_n)\si^{-(n-1)}(\xi_n)Y^nX^{n+1}+\sum_{n=1}^\infty \si(\varphi_n)\si^{-(n-1)}(\eta_n)Y^{n-1}X^n\\ 
&=\sum_{n=0}^\infty \Big( \si(\varphi_n)\si^{-(n-1)}(\xi_n)+\si(\varphi_{n+1})\si^{-n}(\eta_{n+1})\Big) Y^nX^{n+1}.
\end{align*}
This vanishes if and only if each coefficient is zero. Applying $\si^{-1}$ to the coefficient, and shifting $n$ to $n-1$ we see that all coefficients vanish if and only if $\varphi_n$ satisfies the recursion
\begin{equation}
    \varphi_n=-\frac{\si^{-(n-1)}(\xi_{n-1})}{\si^{-n}(\eta_n)}\varphi_{n-1},\qquad \forall n\ge 1.
\end{equation}
By Lemma \ref{lem:useful-lemma}(i)(iii), this can be equivalently expressed as follows:
\[
    \varphi_n = -\frac{\si^{-(n-1)}(\xi_{n-1})}{-\sigma^{-n}(\xi_n)\eta_{-n}}\varphi_{n-1}  
    =\frac{\si^{-(n-1)}(\xi_{n-1})}{\si^{-n}(\si(\xi_{n-1})\xi)\eta_{-n}}\varphi_{n-1}  
    =\frac{1}{\si^{-n}(\xi)\eta_{-n}}\varphi_{n-1}.
\]
Using Lemma \ref{lem:useful-lemma}(ii), the unique solution to this with $\varphi_0=1$ is 
\eqref{eq:phi_n}.
This proves the first part. Now
\[P^2=(1+\varphi_1YX+\varphi_2Y^2X^2+\cdots)P=P,\]
since $XP=0$. For the hermitian property we have
\[P^\ast=\sum_{n\ge 0} (X^\ast)^n(Y^\ast)^n\varphi_n^\ast=\sum_{n\ge 0} Y^nX^n\varphi_n=\sum_{n\ge 0} \varphi_n Y^nX^n=P\]
since $X^n\varphi_n=\si^n(\varphi_n)X^n$ while $Y^n\si^n(\varphi_n)=\varphi_nY^n$. Lastly,
\[PY=P^\ast X^\ast = (XP)^\ast=0.\]
\end{proof}

The following result provides a simplified expression for the coefficients $\varphi_n$ in the extremal projector, in the case when $\xi$ and $\eta$ have a special form.

\begin{Definition}[Special AGWA] \label{def:special}
Let $A$ be an AGWA. We say that $A$ is \emph{special} (or a \emph{special AGWA (SAGWA)}), if the parameters $\xi\in R^\times$ and $\eta\in R$ have the form
\begin{equation}\label{eq:SAGWA}
\xi = \frac{\xi'}{\si(\xi')},\qquad \eta = \frac{\eta'-\si(\eta')}{\si(\xi')},
\end{equation}
for some $\xi'\in\op{Frac} D\setminus\{0\}$ and $\eta'\in\op{Frac} D$.
\end{Definition}

For SAGWAs, the coefficients $\varphi_n$ can be expressed in a summationless formula. Beyond aesthetics, it makes it easier to verify whether or not the denominators are nonzero elements, which is necessary and sufficient for the extremal projector to exist.
Recall that $A'=(R\setminus\{0\})^{-1}A$. 

\begin{Lemma}\label{lem:S}
Let $A$ be an AGWA. Let $\xi',\eta'$ be elements of $\op{Frac}D$ with $\xi'\neq 0$ and consider the following element in the GWA $B=(\op{Frac}D)(\si,t)$:
\begin{equation} \label{eq:formula-for-S}
    S := \xi't+\eta'
\end{equation}
If the two equations in \eqref{eq:SAGWA} hold, then $S$ is central in $B$. The converse holds if $\xi'$ and $\eta'$ belong to $\op{Frac}R$.
\end{Lemma}

\begin{proof}
By the defining relations in a GWA, $S$ is central if and only if $\sigma(S)=S$.
Since $\si(t)=\xi t+\eta$, we have
\begin{equation}
    S-\sigma(S)=\big(\xi'-\xi\sigma(\xi')\big)t+\big(\eta'-\sigma(\eta')-\eta\si(\xi')\big).
\end{equation}
If \eqref{eq:SAGWA} holds, this is zero. Since $(\op{Frac}R)[t]$ is a polynomial ring, the converse holds when $\xi',\eta'\in\op{Frac}R$.   
\end{proof}

\begin{Proposition} \label{prop: special form}
Let $A$ be a SAGWA.
\begin{enumerate}[{\rm (i)}]
\item For any integer $n$,
\begin{equation}\label{eq:formula-for-sigma-n-of-S}
\si^n(t)  = \frac{\xi'}{\si^n(\xi')}t + \frac{\eta'-\si^n(\eta')}{\si^n(\xi')}
\end{equation}
and, in the notation of \eqref{eq:XYn},
\begin{equation}\label{eq:telescope}
    \xi_n = \frac{\xi'}{\si^n(\xi')},\qquad \eta_n = \frac{\eta'-\si^n(\eta')}{\si^n(\xi')}.
\end{equation}
\end{enumerate}
\end{Proposition}

\begin{proof}
    Solving for $t$ in \eqref{eq:formula-for-S} and applying $\sigma^n$, using that $\si(S)=S$,
    we obtain \eqref{eq:formula-for-sigma-n-of-S}.
    By \eqref{eq:SAGWA} we have $\si(\xi')=\xi'/\xi$, which by induction gives $\xi_n=\xi'/\si^n(\xi')$ for all $n\in\Z$. Comparing \eqref{eq:formula-for-sigma-n-of-S} with \eqref{eq:XYn} now gives the formula for $\eta_n$.
\end{proof}

\begin{Remark}
    The point of special AGWAs is that the $n$-term sum \eqref{eq:xin-and-hn} for $\eta_n$ becomes a telescoping sum and thus equals a two-term sum \eqref{eq:telescope} involving $\eta'$.
\end{Remark}

\section{Examples of Extremal Projectors}
\label{sec:examples}

\begin{Example}
    The first Weyl algebra $A_1(\mathbb{C})=\mathbb{C}\langle \partial, x\mid \partial x-x\partial=1\rangle$ is an example of an AGWA with $R=\mathbb{C}$, $D=R[t]$, $\sigma(t)=\xi t+\eta$ where $\xi=1$, $\eta=-1$. An isomorphism $D(\sigma,t)\to A_1(\mathbb{C})$ is given by $X\mapsto x$ and $Y\mapsto \partial$. We have $\xi_{-n}=1$ and $\eta_{-n}=n$, so by \eqref{eq:phi_n} the extremal projector is
    \begin{equation}\label{eq:Weyl-projector}
        P=\sum_{n=0}^\infty \frac{1}{n!}\partial^nx^n.
    \end{equation}
\end{Example}

\begin{Example}
Let $q\in\mathbb{C}\setminus\{0\}$ and suppose $q$ is not a root of unity. The quantum Weyl algebra $A_1^q(\mathbb{C})=\mathbb{C}\langle x,\,y\mid xy=qyx-1\rangle$ is an example of an AGWA with $R=\mathbb{C}$, $D=R[t]$, $\sigma(t)=\xi t+\eta$ where $\xi=q$, $\eta=-1$.
By \eqref{eq:xin-and-hn}, we have
\[\xi_{-n}=q^{-n},\qquad \eta_{-n}=\sum_{i=0}^{n-1}q^{i-n}=q^{-n}[n]_q.\]
Thus, by \eqref{eq:phi_n}, the extremal projector for $A_1^q(\mathbb{C})$ is given by
    \begin{equation}
        P=\sum_{n=0}^\infty \frac{q^{n(n-1)/2}}{[n]_q!}y^n x^n.
    \end{equation}
    Here $[n]_q!=[n]_q[n-1]_q\cdots [1]_q$ and $[k]_q=\frac{q^k-1}{q-1}$. Taking $q\to 1$ we obtain the Weyl algebra projector \eqref{eq:Weyl-projector}.
\end{Example}

\begin{Example}
    The quantum plane $\mathbb{C}_q[x,y]=\mathbb{C}\langle x,y\mid yx=qxy\rangle$ is an AGWA with $R=\mathbb{C}$, $D=R[t]$, $\sigma(t)=q^{-1}t$ so $\xi=q^{-1}$ and $\eta=0$. An isomorphism $D(\sigma,t)\to\mathbb{C}_q[x,y]$ is given by $X\mapsto x, Y\mapsto y$. Since $\eta=0$, the proof of Theorem \ref{thm:extremal-projector} shows that this algebra does not have an extremal projector.
\end{Example}

\begin{Example}
$U(\mathfrak{sl}_2)$ is an affine GWA with $R=\mathbb{C}[h]$, $\sigma(h)=h-2$, $\sigma(t)=t+h$. It is special, since one can take $\xi'=1$ and $\eta'=\big(\frac{h+1}{2}\big)^2$. By \eqref{eq:telescope}, $\xi_{-n}=1$ and $\eta_{-n}=\big(\frac{h+1}{2}\big)^2-\big(\frac{h+1}{2}+n\big)^2=(-n)(h+1+n)$. Using \eqref{eq:phi_n} we recover the extremal projector for $\mathfrak{sl}_2$:
\begin{equation}
    P=\sum_{n=0}^\infty \frac{(-1)^n}{n!}\frac{1}{(h+2)(h+3)\cdots(h+1+n)}f^ne^n.
\end{equation}
We note that the central element $S$ in \eqref{eq:formula-for-S} coincides with the Casimir element $C=fe+\frac{1}{4}h(h+2)$ up to an additive constant of $\frac{1}{4}$.
\end{Example}

\begin{Example}
The quantum group $U_q(\mathfrak{sl}_2)$ is generated by $E,F,K,K^{-1}$ subject to $KEK^{-1}=q^2E$, $KFK^{-1}=q^{-2}F$, $[E,F]=(K-K^{-1})/(q-q^{-1})$. It is an affine GWA with $R=\mathbb{C}[K,K^{-1}]$,  $\sigma(K)=q^{-2}K$, $\sigma(t)=t+\frac{K-K^{-1}}{q-q^{-1}}$. When $q$ is not a root of unity, $\eta_n$ is nonzero for all $n\ge 1$. 
This is furthermore a SAGWA, with $\xi'=1$ and $\eta'=\big(\frac{(qK)^{1/2}-(qK)^{-1/2}}{q-q^{-1}}\big)^2
=\frac{qK+q^{-1}K^{-1}}{(q-q^{-1})^2}+\text{const}$.
Thus $\xi_{-n}=1$ and 
\begin{align}
\eta_{-n} &=
\big(\frac{(qK)^{1/2}-(qK)^{-1/2}}{q-q^{-1}}\big)^2
-\big(\frac{(q^{1+2n}K)^{1/2}-(q^{1+2n}K)^{-1/2}}{q-q^{-1}}\big)^2 \nonumber \\ 
&=-[n]_q[h+n+1]_q
\end{align}
where we set $q^{h+m}=q^mK$ for all $m\in\mathbb{Z}$, and in this example $[x]_q=\frac{q^x-q^{-x}}{q-q^{-1}}$.
We recover the known extremal projector for $U_q(\mathfrak{sl}_2)$, see e.g. \cite{Tolstoy2011}:
\begin{equation}\label{eq:Uqsl2-P}
    P=\sum_{n=0}^\infty \frac{(-1)^n}{[n]_q!}\frac{1}{[h+2]_q[h+3]_q\cdots [h+1+n]_q} F^n E^n.
\end{equation}
The central element $S=\xi' t+\eta'$ coincides with the quantum Casimir element $C_q$ up to an additive constant, see \cite[Prop.~VI.4.1]{Kassel}.
\end{Example}

\begin{Example}
Rueda \cite{Rueda} considered a class of algebras similar to $U(\mathfrak{sl}_2)$. These are associative algebras generated by three symbols $A,B,H$ subject to relations
\begin{equation}
    [H,A]=A,\qquad [H,B]=-B,\qquad AB-\zeta BA=f(H)
\end{equation}
where $\zeta\in\mathbb{C}\setminus\{0\}$ and $f(H)\in\mathbb{C}[H]$ are parameters.
These algebras are affine GWAs with $R=\mathbb{C}[H]$, $\sigma(H)=H-1$ and $\sigma(t)=\zeta t+f(H)$. Thus $\xi=\zeta$, $\eta=f(H)$. With $\zeta=1$ we get Smith's algebras \cite{Smith}.
Theorem \ref{thm:extremal-projector} implies that Rueda's algebras have an extremal projector, whenever $\eta_n\neq 0$ for all $n\ge 1$. We have that $\Omega=2XY+u(H)$ and $f(H) = \frac{1}{2}(\zeta u(H+1)-u(H))$ as in \cite{Rueda}, so that $\sigma(\Omega) = \zeta\Omega$. Then we compute for $n\geq 0$, \begin{equation}
\xi_{-n} = \zeta^{-n}, \qquad \eta_{-n} = \frac{1}{2}\left(\zeta^{-n}u(H+1) - u(H+n+1)\right).
\end{equation} Note that $\eta_{-n}=0$ for some $n\ge 1$ if and only if either $u=0$, or $\zeta$ is a root of unity and $u$ is a constant polynomial.

Otherwise, the coefficients of the extremal projector for $n >0$ are given by \begin{equation}
\varphi_n =  \frac{\zeta^{-n}}{\prod_{k=1}^n\frac{1}{2}(\zeta^{-k}u(H+1)- u(H+1+k))}.
\end{equation}
\end{Example}

\begin{Example}
The diagonal reduction algebra of $\mathfrak{sl}_2$, denoted $\DR(\mathfrak{sl}_2)$, has been defined and studied in several places, see \cite{KhoOgi2011,Herlemont2017,HerOgi2017} and references therein. 
It can be regarded as a $\mathbb{C}(h)$-ring with generators $h_L, e_L, f_L$ subject to
\begin{gather}
    e_L h=(h-2)e_L,\qquad f_L h=(h+2) f_L,\qquad hh_L=h_Lh, \\ 
    e_Lh_L = \frac{h+2}{h}h_Le_L-2e_L, \qquad h_Lf_L = \frac{h+4}{h+2}f_Lh_L-2f_L, \\
    e_Lf_L = \frac{h(h+3)}{(h+1)(h+2)}f_Le_L - \frac{h_L}{h}(h_L-h).
\end{gather}
It can be realized as an affine GWA with $R=\mathbb{C}(h)[h_L]$ and 
\begin{equation}
    \sigma(h) = h-2, \quad \sigma(h_L)= \frac{h+2}{h}h_L - 2,\quad \sigma(t)= \frac{h(h+3)}{(h+1)(h+2)}t - \frac{h_L}{h}(h_L-h).
\end{equation}

The conditions of Proposition \ref{prop: special form} are met, with \begin{equation}
\xi' = \frac{h+3}{h+2},\qquad \eta' = \left(\frac{2h_L-h}{4}\right)^2 + \left(\frac{h+2}{4}\right)^2.
\end{equation}
 By \eqref{eq:formula-for-sigma-n-of-S} one has 
 \begin{multline} 
 \sigma^n(t) = \frac{(h+3)(h+2-2n)}{(h+2)(h+3-2n)}t + \frac{h+2-2n}{h+3-2n} \\ \cdot\left(\left(\frac{2h_L-h} {4}\right)^2-\left(\frac{2\si^n(h_L)-h+2n}{4}\right)^2 + \left(\frac{h+2}{4}\right)^2- \left(\frac{h+2-2n} {4}\right)^2 \right)
 \end{multline}
 To compute $\si^n(h_L)$, one can similarly consider \begin{equation*}
 \xi'_{h_L} = h+2,\qquad \eta'_{h_L}= -\frac{1}{2}h(h+2)
 \end{equation*} to find that \begin{align*}
\si^n(h_L) &= \frac{h+2}{h+2-2n}h_L + \frac{-h(h+2)/2 + (h-2n)(h+2-2n)/2}{h+2-2n} \\
&= \frac{h+2}{h+2-2n}h_L - \frac{2n(h+1-n)}{h+2-2n}.
 \end{align*}
Given this, after some algebraic simplification we find that for all $n\in\Z$:
\begin{equation}
\sigma^n(t) = \frac{(h+3)(h+2-2n)}{(h+2)(h+3-2n)}t - \frac{n(h+2-n)(h_L+1-n)}{(h+3-2n)(h+2-2n)}(h_L-(h+1-n)).
\end{equation}
Consequently, with the notation $\si^n(t)=\xi_n t+\eta_n$ ($n\in\Z$), we find that the extremal projector for the diagonal reduction algebra $\DR(\Fsl_2)$ of $\Fsl_2$ is given by
\begin{equation}
    P=\sum_{n=0}^\infty \frac{\xi_{-n}}{\eta_{-n}\cdots \eta_{-2}\eta_{-1}} f_L^n e_L^n.
\end{equation}
\end{Example}

\begin{Example} \label{ex:sl3plus}
$U(\mathfrak{sl}_3^+)$ has generators $X=E_{12}, Y=E_{23}, c=E_{13}$ with $[X,Y]=c$ and $c$ central. It is an affine GWA with $R=\mathbb{C}[c]$, $\si(c)=c$ and $\si(t)=t+c$. By \eqref{eq:phi_n}, it has an extremal projector 
\begin{equation}
P = \sum_{n=0}^\infty \frac{(-1)^n}{n!c^n}Y^nX^n.
\end{equation}
\end{Example} 

\begin{Example} 
$U(\mathfrak{osp}(1|2))$ is generated by $x,y,h$ subject to
\begin{equation}
    [h,x]=x,\quad [h,y]=-y,\quad xy+yx=h.
\end{equation}
This is an affine GWA with $R=\mathbb{C}[h]$, $\sigma(h)=h-1$, $\sigma(t)=-t+h$.
 It is also special in the sense of Definition \ref{def:special}, with
 \begin{equation*}
 \xi' = t-\frac{2h+1}{4},\qquad \eta' = -\frac{2h+1}{4}t + \frac{h(h+1)}{4}.
 \end{equation*}
The central element in this case is
\begin{equation}
    S = \xi' t+\eta' = t^2-\frac{2h+1}{2}t+\frac{h(h+1)}{4}.
\end{equation}
We note that, up to constants, $\xi'$ is Leśniewski's anti-central element of $U(\Fosp(1|2))$ and $S$ is the quadratic Casimir for $\Fosp(1|2)$, see \cite{Les95}.
Theorem \ref{thm:extremal-projector} recovers the extremal projector for $\mathfrak{osp}(1|2)$, see e.g. \cite{Tolstoy2011,HarWil2022} for details:
\begin{equation}
P=\sum_{n=0}^\infty \varphi_n y^n x^n,\qquad\varphi_n=\begin{cases}\frac{1}{k!(h+1)(h+2)\cdots (h+k)},&n=2k\\ \frac{-1}{k!(h+1)(h+2)\cdots (h+k+1)},&n=2k+1\end{cases}.
\end{equation}
\end{Example}

\begin{Example}
The dynamical Weyl algebra is the reduction algebra associated to $U(\mathfrak{sp}_2)\to W(2)\rtimes U(\mathfrak{sp}_2)$.
Explicitly, it is a $\C(h)$-ring generated by $X$ and $Y$ subject to
\begin{gather}
Xh=(h-1)X,\qquad Yh=(h+1)Y,\\
XY=\frac{h+2}{h+1}YX-1.
\end{gather}
It is an AGWA with $R=\C(h)$, $\sigma(h)=h-1$, $\sigma(t)=\frac{h+2}{h+1}t-1$. Furthermore, computations reveal that
\begin{equation}
\xi_{-n}=\frac{h+2}{h+2+n},\qquad 
\eta_{-n}=\frac{n(2h+4+n-1)}{2(h+2+n)}.
\end{equation}
Thus we discover that the dynamical Weyl algebra has an extremal projector given by
\begin{equation}
    P=\sum_{n=0}^\infty \big(\prod_{k=1}^n\frac{h+1+k}{k(h+1+(k+1)/2)}\big)Y^nX^n.
\end{equation}
We observe that formally taking $h\to\infty$ we obtain the Weyl algebra projector \eqref{eq:Weyl-projector}.
This is the expected behavior in dynamical quantum algebra theory.
\end{Example}

\begin{Example}
It is possible that $\sigma$ has infinite order, but all $\eta_n$ are zero. For example, if $\sigma(t)=2 t$.
For these GWAs there is no extremal projector. The proof shows $\varphi_0$ has to be zero, contradicting $\varphi_0=1$.
\end{Example}

\section{Extremal Projectors for Truncated Affine GWAs}
\label{sec:truncated}

\subsection{Truncated AGWAs}

Let $A=D(\sigma,t)$ be an affine GWA, $D=R[t]$. Assume now that $\sigma$ as an automorphism of $D$, has finite order $p$. Then $X^p$ and $Y^p$ are central and we define the \emph{truncated GWA}
\begin{equation}
    A^{(p)}=A/\langle X^p, Y^p\rangle.
\end{equation}

\begin{Theorem} Suppose that $\sigma$ has order $p$ and that $\eta_n\neq 0$ for $1\le n\le p-1$. Then, after localizing at $R\setminus\{0\}$, the truncated GWA $A^{(p)}$ has an extremal projector $P$ explicitly given by
    \begin{equation}
    P=\sum_{n=0}^{p-1} \varphi_nY^nX^n. 
    \end{equation}
\end{Theorem}

\begin{proof}
The same calculation as before leads to
\begin{equation}
    0=XP=\sum_{n=0}^{p-2} 
    \Big( \si(\varphi_n)\si^{-(n-1)}(\xi_n)+\si(\varphi_{n+1})\si^{-n}(\eta_{n+1})\Big) Y^nX^{n+1}.
\end{equation}
The rest of the proof is the same.
\end{proof}

\subsection{Examples}

\begin{Example}
Let $p\ge 3$ be an integer. Consider
$U_q(\Fsl_2)/\langle E^p, F^p\rangle$ with $q$ a primitive $N$th root of unity, where $N=2p$. The formula for $P$ is the same as in \eqref{eq:Uqsl2-P}, but the sum stops at $n=p-1$.
\end{Example}

\begin{Example}
$U\big(\mathfrak{sl}(1|1)\big)$ is the associative algebra with generators $e,f,h$ subject to $e^2=f^2=0$, $ef+fe=h$, $h$ central.
$U(\mathfrak{sl}(1|1))$ is isomorphic to the truncated GWA $A^{(2)}$ where $A=D(\si,t), D=R[t], R=\mathbb{C}[h], \sigma(h)=h, \sigma(t)=-t+h$. The isomorphism takes $e$ to $X$, and $f$ to $Y$.
We recover the known extremal projector 
\begin{equation}
P_{\mathfrak{sl}(1|1)}=1-\frac{1}{h}fe.    
\end{equation}
\end{Example}

\begin{Example}
The quantum group version of the previous case $U_q\big(\mathfrak{sl}(1|1)\big)$ is straightforward: it has generators $E,F,K,K^{-1}$ with $E^2=F^2=0$, $K$ central and $EF+FE=\frac{K-K^{-1}}{q-q^{-1}}$. We obtain its extremal projector as $P=1-\frac{q-q^{-1}}{K-K^{-1}}FE$.
\end{Example}

\begin{Example}
We can also construct an extremal projector for a more interesting algebra: the diagonal reduction algebra of $\Fsl(1|1)$. It is denoted $\DR\big(\Fsl(1|1)\big)$ and is generated as a $\mathbb{C}(h)$-ring by $h_L, e_L, f_L$ subject to relations
\begin{gather}
    e_Lf_L=-f_Le_L+h_L - \frac{1}{h}(h_L)^2, \\ 
    (e_L)^2=0,\quad (f_L)^2=0, \\ 
    h, h_L\text{ central}.
\end{gather}
This is itself a truncated AGWA with $\xi=-1$, $\eta=h_L-\frac{1}{h}(h_L)^2$ and extremal projector
\begin{equation}
    P_{\DR(\mathfrak{sl}(1|1))} = 1+\frac{h}{(h_L)^2-hh_L}f_Le_L.
\end{equation}
\end{Example}

\section{Reduction Algebras for Generalized Weyl Algebras}
\label{sec:reduction-algebras}
It is well-known that when we have an algebra map $U(\Fg)\to A$ subject to conditions, we get an algebra structure on the double coset space $A/\II$ using the extremal projector for $\Fg$, see \cite{KhoroshkinOgievetsky2008}. When $A$ is $U(\Fg)\rtimes B$ (localized at $U(\Fh)\setminus\{0\}$), the resulting algebra is a dynamical quantum group deformation of the algebra $B$.

Now that we have an extremal projector for affine GWAs, we can construct and study several new associative algebras. Suppose that $A$ is an affine GWA and \[j:A\to B\] is an algebra map to some associative algebra $B$.
Let
\begin{equation}
I=B \cdot j(X),\quad M=B/I,\quad Z=N_B(I)/I,\quad \II=j(Y)\cdot B+B\cdot j(X).
\end{equation}

\begin{Theorem}
Assume the following two properties hold:
\begin{enumerate}[{\rm (1)}]
\item The images under $j$ of the denominators in $\varphi_n$ from \eqref{eq:phi_n} are contained in an invertible Ore denominator set in $B$.
\item The action of $j(X)$ by left multiplication on $M$ is locally nilpotent.
\end{enumerate}
Then there is a well-defined map
$P_M: M\to M$ given by 
\begin{equation}
    P_M(m)=\sum_{n=0}^\infty j(\varphi_n) j(Y)^n j(X)^n \cdot m.
\end{equation}
Here $\cdot$ denotes the left $B$-module structure on $M=B/I$.
Furthermore, the restriction $Q|_Z$ of the canonical projection
$Q:B/I\to B/\II$ to $Z$ is invertible with inverse
$\tilde P_M:B/\II\to Z$, $\tilde P_M(b+\II )= P_M(b+I)$.
The multiplication (diamond product) $\diamond$ in $B/\II$ which makes $Q|_Z$ an algebra isomorphism is given by
\begin{equation}
    \bar b\diamond\bar c = Q\big(b \cdot P_M(c+I)\big)
\end{equation}
for $b,c\in B$, with $\bar b=b+\II$.
\end{Theorem}

\begin{proof}
    That the map $P_M$ is well-defined is clear by the assumptions: The sum is finite since $j(X)^n\cdot m=0$ for $n\gg 0$ by (2), and $j(\varphi_n)\in B$ by (1).
    That $\tilde P_M$ is well-defined follows from $PY=0$ and $XP=0$. Since $P\equiv 1$ modulo $Y\bar A$, we have $Q|_Z\circ \tilde P_M=\mathrm{Id}_{B/\II}$. If $n\in N_B(I)$ then $P_M(n+I)=n+I$ by definition of $P_M$, since $j(X)n\in I$. This shows that $\tilde P_M\circ Q|_Z=\mathrm{Id}_Z$. Thus $Q|_Z$ and $\tilde P_M$ are mutually inverse.
    Lastly, $\diamond$ by definition satisfies 
    \[\tilde P_M(\bar b\diamond \bar c) = \tilde P_M(\bar b) \tilde P_M(\bar c)=P_M(b+I)P_M(c+I).\]
    Applying $Q$ to both sides and using that $P_M(b+I) \in b+j(Y)\cdot B+I$ and $j(Y)\cdot B\subseteq\ker Q$, the formula is proved.
\end{proof}

\begin{Example}
    To illustrate these ideas, we consider the following simple example. Let $\Fsl_n^+$ denote the nilpotent Lie algebra of all strictly upper-triangular $n\times n$-matrices with basis $E_{ij}$ ($1\le i<j\le n$). Consider the algebra inclusion of enveloping algebras
    \begin{equation}
        U(\Fsl_3^+)\to U(\Fsl_4^+), \qquad E_{ij}\mapsto E_{ij}, \quad 1\le i<j\le 3.
    \end{equation}
Localize both algebras with respect to the denominator set $S=\{(E_{13})^n\mid n\ge 0\}$. This is a (left and right) Ore denominator set in both; in $S^{-1}U(\Fsl_4^+)$ we have
\begin{align}
    E_{34} \frac{1}{E_{13}} &= \frac{1}{E_{13}} E_{34} + \frac{1}{E_{13}^2} E_{14} \\ &=\frac{1}{E_{13}} E_{34} + E_{14} \frac{1}{E_{13}^2}, \\
    E_{ij} \frac{1}{E_{13}}
    &=\frac{1}{E_{13}} E_{ij},\quad (i,j)\in\{(1,2),(1,3),(2,3),(1,4),(2,4)\}.
\end{align}
Put
\begin{equation}
    A=S^{-1}U(\Fsl_3^+),\qquad B=S^{-1}U(\Fsl_4^+).
\end{equation}
Following Example \ref{ex:sl3plus}, we put $X=E_{12}$, $Y=E_{23}$, and $c=E_{13}$ which is central in $\Fsl_3^+$ (but not in $\Fsl_4^+$).
Let $Z$ denote the reduction algebra. Explicitly,
\begin{equation}
    Z=B/\II, \qquad \II=YB+BX
\end{equation}
equipped with the diamond product. The algebra $Z$ is generated as a $\C[c,c^{-1}]$-ring by $e_i = E_{i4}+\II$ satisfying defining relations
\begin{align}
e_2e_1 &= e_1e_2, & 
e_3e_1 &= e_1e_3, & 
e_3e_2 &= e_2e_3 + c^{-1}e_2e_1, \label{eq:Z-rel}\\ 
e_1 c^{-1} &= c^{-1} e_1, &
e_2 c^{-1} &= c^{-1} e_2, &
e_3 c^{-1} &= c^{-1} e_3 + c^{-2} e_1.
\end{align}
The only non-trivial relation to check is the third relation in \eqref{eq:Z-rel} so we provide a proof. First, since $[X,e_1]=[E_{12},E_{14}]=0$ and likewise $[X,e_3]=0$ we have
\begin{equation}
    e_2e_3 = \bar E_{24}\diamond \bar E_{34} = (E_{24}E_{34})+\II. 
\end{equation}
The nontrivial diamond product is
\begin{align}
    e_3e_2 &= \bar E_{34}\diamond \bar E_{24} \nonumber \\ 
    &=E_{34}E_{24} + [E_{34},E_{23}]\frac{-1}{c}[E_{12},E_{24}] +\II \nonumber \\ 
    &=E_{24}E_{34} + E_{24}\frac{1}{c} E_{14} + \II\nonumber \\
    &=e_2e_3 + c^{-1} e_2e_1.
\end{align}
We note that this reduction algebra has a $\C[c^{-1}]$-order, namely the $\C[c^{-1}]$-subring generated by $e_1,e_2,e_3$. The ordering relations above prove that it is free over $\C[c^{-1}]$. This subring is a deformation of the $\C[c^{-1}]$-order generated by $E_{i4}$ ($i=1,2,3$) inside the localized enveloping algebra $S^{-1}U(\mathfrak{g})$ where $\Fg$ is the (non-abelian) Lie subalgebra of $\Fsl_4^+$ spanned by $E_{13}$ and $E_{i4}$ ($i=1,2,3$). The second term in the third relation \eqref{eq:Z-rel} is the new term appearing in the reduction algebra.
\end{Example}

\end{document}